\documentclass[12pt]{amsart}
\usepackage{amsmath,amssymb,amsthm}

\usepackage{setspace}
\usepackage{enumitem}

\usepackage[colorlinks=true,linkcolor=blue,citecolor=blue]{hyperref}

\usepackage[cmtip,all]{xy}

\usepackage{xcolor}
\newtheorem{theorem}{Theorem}[section]

\newtheorem{definition}{Definition}[section]
\newtheorem{lemma}[theorem]{Lemma}
\newtheorem{prop}[theorem]{Proposition}

\newtheorem{cor}[theorem]{Corollary}

\newtheorem*{mainthm}{Theorem}
\theoremstyle{remark}
\newtheorem{rem}[theorem]{Remark}
\newtheorem{example}[theorem]{Example}

\begin{document}

\title
{Dynamically Large Sets Under Non-homogeneous Spectra}

\author{Arpita Ghosh}
\curraddr{Department of Mathematics, University of Haifa, Israel}
\email{arpi.arpi16@gmail.com}




\begin{abstract}
For $\alpha>0$ and $\gamma\in (0,1)$, the non-homogeneous spectrum $\Phi_{\alpha,\gamma}(n)=\lfloor\alpha n+\gamma\rfloor$ is known to preserve many notions of largeness in $\mathbb N$, among them central sets, IP sets, C-sets and strongly central sets. We study the families introduced by Glasscock and Le: dynamically central syndetic sets (return-time sets $R(x,U)$ with $x\in U$ in a minimal system), sets of pointwise recurrence, and dynamically central piecewise syndetic sets. We prove that $\Phi_{\alpha,\gamma}$ preserves each of these families, and that $\Phi_{\alpha,\gamma}^{-1}$ preserves dynamically central syndetic sets, if and only if $0<\gamma<1$, or $\gamma=0$ and $\alpha$ is rational. The case $\gamma=0$ is decided by one-sided Bohr sets, which are dynamically central syndetic although they avoid a neighbourhood of $0$ on one side. 
\end{abstract}

\maketitle

\section{Introduction}

\subsection{Dynamically central syndetic sets}
Let $(X,T)$ be a \emph{minimal topological dynamical system}: $X$ is a compact metric space and $T\colon X\to X$ is a continuous map such that every forward orbit is dense. For $x\in X$ and a nonempty open set $U\subseteq X$, the \emph{return-time set} is
\[
R(x,U):=\{n\in\mathbb N:\ T^nx\in U\}.
\]
A set $A\subseteq\mathbb N$ is \emph{dynamically syndetic} if $A\supseteq R(x,U)$ for some minimal system $(X,T)$, some $x\in X$ and some nonempty open $U$. If moreover $x\in U$, then $A$ is \emph{dynamically central syndetic}. We write $d\mathcal S$ and $dc\mathcal S$ for these two families.

These sets have appeared under several names. Bergelson, Hindman and Strauss \cite{BHS12} call them \emph{strongly central} and \emph{very strongly central} sets respectively. In the work of Dong, Huang, Shao and Ye on disjointness of topological dynamical systems \cite{DSY12,HY05,HSY20} they are the \emph{m-sets} and \emph{sm-sets}. Recently, Glasscock and Le \cite{GL25} characterised $dc\mathcal S$ as the family of sets belonging to syndetic, idempotent filters. This is a ``global'' analogue of the classical description of Furstenberg's central sets \cite{Fur81} as members of minimal idempotent ultrafilters.

Every member of $dc\mathcal S$ is syndetic and central, but $dc\mathcal S$ behaves quite differently from the family $\mathcal C$ of central sets. It is not partition regular, and membership is decided by the behaviour of a set near $0$ in a dynamical sense, as our results make precise. Dual to $dc\mathcal S$ is the family $dc\mathcal T$ of \emph{sets of pointwise recurrence}: $B\in dc\mathcal T$ if for every minimal $(X,T)$, every $x\in X$ and every open $U\ni x$ there is $n\in B$ with $T^nx\in U$. Equivalently, $B$ meets every member of $dc\mathcal S$. Glasscock and Le also consider the family $dc\mathcal{PS}$ of \emph{dynamically central piecewise syndetic sets}, the sets containing $D\cap B$ with $D\in dc\mathcal S$ and $B\in dc\mathcal T$. They show that
\[
dc\mathcal{S}\ \subsetneq\ \mathcal{C}\ \subsetneq\ dc\mathcal{PS}\ \subsetneq\ d\mathcal{PS}\ =\ \mathcal{PS}.
\]
Glasscock and Le also answered a question of Host, Kra and Maass \cite[Question 2.13]{HKM}. They asked whether there is a purely combinatorial characterization of sets of $dc\mathcal T$ and Glasscock and Le answered this question positively \cite[Theorem~A]{GL26}.

\subsection{Non-homogeneous spectra}
For $\alpha>0$ and $\gamma\in\mathbb R$ let
$
\Phi_{\alpha,\gamma}(n)=\lfloor\alpha n+\gamma\rfloor $.
The set $\Phi_{\alpha,\gamma}(\mathbb N)$ is the $\gamma$-non-homogeneous spectrum of $\alpha$, in the terminology of Graham, Lin and Lin \cite{GLL78}; such sets go back to Skolem \cite{S157,S257} and Bang \cite{B57}. Following Hindman and Johnson \cite{HJ12}, we also call the map $\Phi_{\alpha,\gamma}$ a spectrum. When $\alpha<1$ one may have $\Phi_{\alpha,\gamma}(n)=0$ for small $n$; we always regard $\Phi_{\alpha,\gamma}(A)$ as the subset $\Phi_{\alpha,\gamma}(A)\cap\mathbb N$ of $\mathbb N$.

Bergelson, Hindman and Kra \cite{BHK96} showed that for $\alpha>0$ and $0<\gamma<1$, the map $\Phi_{\alpha,\gamma}$ sends $\Delta$-sets, IP sets and central sets, and their duals, to sets of the same kind. Hindman and Johnson \cite{HJ12} extended this to C-sets, J-sets, strongly central sets (that is, $d\mathcal S$) and piecewise syndetic sets, together with several dual families. Li and Liang \cite{LL22} gave a unified dynamical treatment. They pass to the suspension flow of an invertible system and observe that sampling it at times $n/\alpha$ turns $\Phi_{\alpha,\gamma}$ into a dynamical operation. With this, they characterise the families of essential $\mathcal F$-sets preserved by all spectra, which recovers the preservation of IP sets, C-sets, D-sets and quasi-central sets. In all of these works the restriction $0<\gamma<1$ is imposed, in part for technical reasons.

\subsection{Main results}
It is natural to ask how the Glasscock--Le families behave under spectra, and whether the restriction on $\gamma$ is needed. Our main result gives a complete answer.

\begin{mainthm}[Theorem~\ref{class}]
Let $\alpha>0$ and $\gamma\in\mathbb R$, and write $\Phi=\Phi_{\alpha,\gamma}$. The following are equivalent:
\begin{enumerate}
\item[(i)] $\Phi(A)\in dc\mathcal S$ for every $A\in dc\mathcal S$;
\item[(ii)] $\Phi^{-1}(D)\in dc\mathcal S$ for every $D\in dc\mathcal S$;
\item[(iii)] $\Phi(B)\in dc\mathcal T$ for every $B\in dc\mathcal T$;
\item[(iv)] $\Phi(E)\in dc\mathcal{PS}$ for every $E\in dc\mathcal{PS}$;
\item[(v)] $0<\gamma<1$, or $\gamma=0$ and $\alpha\in\mathbb Q$.
\end{enumerate}
\end{mainthm}

Three features of this result are worth stressing.

First, there is no arithmetic condition on $\alpha$ when $0<\gamma<1$; the case $\gamma\in(0,1)$ of (i) is Theorem~\ref{main}. The proof follows the suspension-flow strategy of Li and Liang \cite{LL22}. We realise $\Phi_{\alpha,\gamma}(R(x,U))$ as a return-time set of the time-$1/\alpha$ map of the suspension, starting at height $-\gamma/\alpha$. We then show that time-$\beta$ maps of minimal flows have minimal orbit closures (Lemma~\ref{rettimebeta}). The new point is that the base point lands in the open set because $\gamma$ lies in the interior of $(0,1)$. This is exactly what dynamical \emph{centrality} requires, and it is invisible for families such as $d\mathcal S$ or $\mathcal{PS}$.

Second, the condition on $\gamma$ is sharp, and the boundary case $\gamma=0$ is decided by the arithmetic of $\alpha$. The negative results rest on two observations.
\begin{enumerate}
\item Every member of $dc\mathcal{PS}$ is a set of Bohr recurrence (Lemma~\ref{bohr}).
\item For irrational $\eta$ the \emph{one-sided} Bohr sets $\{m:\{m\eta\}\in(0,\varepsilon)\}$ and $\{m:\{m\eta\}\in(1-\varepsilon,1)\}$ belong to $dc\mathcal S$ (Lemma~\ref{onesided}).
\end{enumerate}
For $\gamma=0$ and irrational $\alpha$, a one-sided Bohr set in $\{n\alpha\}$ is pushed by $\lfloor\alpha n\rfloor$ onto a set that avoids a Bohr neighbourhood of $0$. For $\gamma\notin[0,1)$, the shift by $\lfloor\gamma\rfloor$ has the same effect.

Third, the four families in (i)--(iv) are preserved for exactly the same parameters. For (iii), this follows from (ii) by duality. For (iv) we use, in addition, an injective section of $\Phi$ along which $dc\mathcal S$ can be both pushed forward and pulled back (Lemma~\ref{dcPScrit}).

\subsection{Organisation}
Section~2 proves Theorem~\ref{main}. Section~3 contains the sum--product results and the examples. Section~4 proves the classification, Theorem~\ref{class}. Section~5 lists open problems.

\vspace{0.3cm}

\subsection{Disclosure of the use of AI}~ The author used generative AI (Claude) to assist with literature searches and language editing.  Generative AI was not used to generate mathematical results or proofs; all mathematical content is the work of the author, and the author take full responsibility for it.

\section{Preservation of dynamically central syndetic sets}
In this section, we investigate the Beatty map invariance of $ dcS$-sets. In particular, the main result of this section is:
\begin{theorem}\label{main}
Let $\alpha>0$ and $\gamma\in(0,1)$. If $A\in dc\mathcal{S}$, then $\Phi_{\alpha,\gamma}(A)\in dc\mathcal{S}$.
\end{theorem}

Before proceeding, we record two standard reductions.

\begin{lemma}\label{linver}
Let $(X,T)$ be minimal, $x\in U$ with $U\subseteq X$ open. Then there is a minimal system $(\tilde X,\sigma)$ with $\sigma$ a homeomorphism, a point $\tilde x$ and an open set $\tilde U\ni\tilde x$ such that $R_\sigma(\tilde x,\tilde U)=R_T(x,U)$.
\end{lemma}

\begin{proof}
Since $T(X)$ is a nonempty closed $T$-invariant set, minimality gives $T(X)=X$. Let
\[
\tilde X=\{(x_k)_{k\in\mathbb Z}\in X^{\mathbb Z}: Tx_k=x_{k+1}\ \text{for all }k\},
\]
with the shift $\sigma((x_k)_k)=(x_{k+1})_k$.
The space $X^{\mathbb Z}$ is compact and metrizable. For each $k$ the set
$\{(x_j)_j: Tx_k=x_{k+1}\}$ is closed, because $T$ and the coordinate projections are
continuous; hence $\tilde X$ is closed, so compact and metrizable. The map $\sigma$ maps
$\tilde X$ onto itself and is continuous, with continuous inverse
$\sigma^{-1}((x_k)_k)=(x_{k-1})_k$.

Let $y\in X$. Put $y_k=T^ky$ for $k\ge 0$, and, using $T(X)=X$, choose
inductively $y_{-1},y_{-2},\dots$ with $Ty_{-k-1}=y_{-k}$. Then $(y_k)_k\in\tilde X$. In
particular $\tilde X\neq\varnothing$, and there is $\tilde x\in\tilde X$ with $x_0=x$.

Let $\tilde y=(y_k)_k$ and $\tilde z=(z_k)_k$ be points of $\tilde X$,
and let $W$ be a neighbourhood of $\tilde z$. We must find $n\ge 1$ with
$\sigma^n\tilde y\in W$. Fix a metric $d$ on $X$. We may assume that $W$ is a basic neighbourhood in the product topology on $\tilde X$. Therefore, consider
\[
W= \cdots X \times X \cdots \times \prod_{k=-N}^N B_d(z_k, \epsilon) \times X \times X \times \cdots
\]
for some $N\in\mathbb N$ and $\varepsilon>0$. Here $B_d(z_k, \epsilon)$ denotes the open ball with radius $\epsilon$ around $z_k$ in $X$.

By uniform continuity of
$T,T^2,\dots,T^{2N}$ on the compact space $X$, there is $\delta>0$ such that
$d(u,v)<\delta$ implies $d(T^ju,T^jv)<\varepsilon$ for $0\le j\le 2N$.
By minimality the forward orbit $\{T^n(Ty_{-N}):n\ge 0\}$ is dense in $X$, so there is
$n\ge 1$ with $d(T^ny_{-N},z_{-N})<\delta$. For $-N\le k\le N$ write $j=k+N\in[0,2N]$; then
\[
(\sigma^n\tilde y)_k=y_{n+k}=T^{j}\big(T^ny_{-N}\big),\qquad z_k=T^{j}z_{-N},
\]
so $d\big((\sigma^n\tilde y)_k,z_k\big)<\varepsilon$. Hence $\sigma^n\tilde y\in W$. Thus
every forward $\sigma$-orbit is dense, i.e.\ $(\tilde X,\sigma)$ is minimal.

Let $\pi_0\colon\tilde X\to X$, $\pi_0(\tilde w)=w_0$. It is continuous
and satisfies $\pi_0\circ\sigma^n=T^n\circ\pi_0$. Put $\tilde U=\pi_0^{-1}(U)$, which is
open and contains $\tilde x$ because $x_0=x\in U$. For $n\in\mathbb N$,
\[
\sigma^n\tilde x\in\tilde U\iff T^n\pi_0(\tilde x)\in U\iff T^nx\in U,
\]
so $R_\sigma(\tilde x,\tilde U)=R_T(x,U)$.
\end{proof}

\subsection{Suspension flow}\label{susflow}~
From now on let $(X,T)$ be minimal with $T$ a homeomorphism. Let
\[
\widetilde{\Sigma X} = X\times[0,1]\,/\,\big((y,1)\sim(Ty,0)\big)
\]
be the suspension, a compact metrizable space, and write $[y,s]$ for the class of $(y,s)$; every point has a unique representative with $s\in[0,1)$. The suspension flow is
\[
\varphi_t[y,s]=\big[T^{\lfloor s+t\rfloor}y,\ \{s+t\}\big],\qquad t\in\mathbb R,
\]
a continuous action of $(\mathbb R,+)$ by homeomorphisms. We use three facts:
\begin{enumerate}
\item[(F1)] $\varphi_t[y,0]=[T^ty,0]$ if $t\in\mathbb Z$, and $\varphi_t[y,0]\notin X\times\{0\}$ if $t\notin\mathbb Z$.
\item[(F2)] Let $q: X \times [0, 1]\to \widetilde{\Sigma X}$ be the  the quotient map.  Since $\{T^ky:k\ge0\}$ is dense in $X$ by minimality, the set
$\{T^ky:k\ge 0\}\times[0,1)$ is dense in $X\times[0,1]$.
 Note the orbit of $[y,s]$ is
$q\big(\{T^ky:k\in\mathbb Z\}\times[0,1)\big)$. Since $q$ is continuous and surjective, it preserves dense sets. Therefore, $(\widetilde{\Sigma X}, \mathbb{R})$ is minimal. Note that we identified $\mathbb{R}$ with the collection $(\varphi_t)_{t \in \mathbb{R}}$.
\item[(F3)] For $0<\delta<1$ and open $U\subseteq X$, the set $\{[y,s]: y\in U,\ s\in(1-\delta,1)\}$ is open in $\widetilde{\Sigma X}$, since the quotient map restricted to $X\times(0,1)$ is a homeomorphism onto an open subset of $\widetilde{\Sigma X}$.
\end{enumerate}

\begin{lemma}\label{rettimebeta}
Let $\beta>0$ and $S=\varphi_\beta$. For every $p\in\widetilde{\Sigma X}$, the closure $Z$ of $\{S^m p: m\ge 0\}$ is $S$-invariant and $(Z,S)$ is minimal.
\end{lemma}

\begin{proof}
Let us consider the poset $\mathcal{I}_S:= \{B \subseteq \widetilde{\Sigma X}: B \text{ is closed and }  S(B)\subseteq B \}$ with $\supseteq$. It turns out to be non-empty as $Z \in \mathcal{I}_S$.   Thus by Zorn's lemma there is a nonempty closed set $M\subseteq\widetilde{\Sigma X}$ that is minimal. Then $S(M) \subseteq M$, since $S(M)$ is also sits inside $\mathcal{I}_S$, thus $S(M)=M.$ As $S$ is a homeomorphism,  hence $S^k(M)=M$ for all $k\in\mathbb Z$. 

\medskip
The set $K=\bigcup_{t\in[0,\beta]}\varphi_t(M)$ is compact, as the continuous image of $M\times[0,\beta]$. It is invariant under the flow because for $s\in\mathbb R$ and $t\in[0,\beta]$ write $s+t=k\beta+t'$ with $k\in\mathbb Z$, $t'\in[0,\beta)$; then $\varphi_{s+t}(M)=\varphi_{t'}(S^k M)=\varphi_{t'}(M)\subseteq K$. Therefore, 
\[
\varphi_s(K) \subseteq \bigcup_{t\in[0,\beta]}\varphi_{s+t}(M) \subseteq \bigcup_{t\in[0,\beta]}K=K.
\]

By (F2), $(\widetilde{\Sigma X}, (\varphi_s)_{s \in \mathbb{R}})$ is a minimal dynamical system, hence $K=\widetilde{\Sigma X}= \bigcup_{t\in[0,\beta]}\varphi_t(M).$ Thus  $p=\varphi_t(q)$ for some $q\in M$ and $t\in[0,\beta]$. Since $\varphi_t$ is a homeomorphism commuting with $S$, the set $(\varphi_t(M), S)$ is a minimal dynamical system, as 
\[
\varphi_t(M)= \varphi_t(\overline{\{S^mx: m \ge 0\}}) \subseteq \overline{\varphi_t({\{S^mx: m \ge 0\}})}=\overline{\{S^m (\varphi_t(x)): m \ge 0\}} \subseteq \overline{\varphi_t(M)}= \varphi_t(M), 
\]
which forces $\overline{\{S^m (\varphi_t(x)): m \ge 0\}} = \varphi_t(M).$
Since $p \in \varphi_t(M)$, therefore by the definition of a minimal system we have $Z=\overline{\{S^m p: m\ge 0\}}=\varphi_t(M)$.
\end{proof}

\begin{proof}[Proof of Theorem~\ref{main}]
Let $A\in dc\mathcal{S}$, so $A\supseteq R(x,U)$ for some minimal $(X,T)$, open $U$ and $x\in U$. By Lemma~\ref{linver} we may assume that $T$ is a homeomorphism. Put $\Phi=\Phi_{\alpha,\gamma}$, $\beta=1/\alpha$, $S=\varphi_\beta$ on the suspension $\widetilde{\Sigma X}$, and define
\[
W=\{\varphi_{-r}[u,0]:\ u\in U,\ 0<r<\beta\},\qquad p=\varphi_{-\gamma\beta}[x,0].
\]

\emph{$W$ is open.} Fix $0<\delta<\min(1,\beta)$. For $0<r<\delta$ we have $\varphi_{-r}[u,0]=[T^{-1}u,1-r]$, so
$W_\delta:=\{\varphi_{-r}[u,0]: u\in U,\ 0<r<\delta\}=\{[y,s]: y\in T^{-1}U,\ s\in(1-\delta,1)\}$, which is open by (F3). For $c\ge 0$,
$\{\varphi_{-r}[u,0]: u\in U,\ c<r<c+\delta\}=\varphi_{-c}(W_\delta)$ is open, and $(0,\beta)=\bigcup_{c\in[0,\beta-\delta]}(c,c+\delta)$. Hence $W= \bigcup_{c\in[0,\beta-\delta]}\varphi_{-c}(W_\delta)$ is a union of open sets.

\emph{$p\in W$.} Take $u=x$ and $r=\gamma\beta$, which lies in $(0,\beta)$ because $0<\gamma<1$.

\emph{Returns of $p$ to $W$ lie in $\Phi(A)$.} Let $m\in\mathbb N$ with $S^m p\in W$. Then $S^mp=\varphi_{(m-\gamma)\beta}[x,0]=\varphi_{-r}[u,0]$ for some $u\in U$ and $r\in(0,\beta)$, hence
\[
\varphi_{(m-\gamma)\beta+r}[x,0]=[u,0].
\]
By (F1), $n:=(m-\gamma)\beta+r$ is an integer and $T^nx=u\in U$. Moreover $n>(m-\gamma)\beta>0$, so $n\in\mathbb N$ and $n\in R(x,U)\subseteq A$. Finally
\[
\alpha n+\gamma=(m-\gamma)+\alpha r+\gamma=m+\alpha r,\qquad 0<\alpha r<1,
\]
so $\Phi(n)=m$, i.e.\ $m\in\Phi(A)$.

 Let $Z$ be the closure of $\{S^mp:m\ge0\}$. By Lemma~\ref{rettimebeta}, $(Z,S)$ is a minimal system; $W\cap Z$ is open in $Z$ and contains $p$. By the previous paragraph,
\[
R_S(p,\,W\cap Z)\subseteq\Phi(A),
\]
so $\Phi(A)\in dc\mathcal{S}$.
\end{proof}

\begin{example}\label{rot}
For a rotation the proof can be made completely explicit. Let $T(x)=x+\theta$ on $\mathbb T=\mathbb R/\mathbb Z$, let $U\ni 0$ be an open interval and $A=\{n\in\mathbb N:\{n\theta\}\in U\}$. With $\beta=1/\alpha$ put
\[
g_0=(\gamma\beta,\,-\gamma\beta\theta),\qquad \omega=(-\beta,\,\beta\theta)\in\mathbb T^2,
\]
\[
W=\{(s,t)\in\mathbb T^2:\ \exists\,r\in(0,\beta)\ \text{with}\ r\equiv s \pmod 1\ \text{and}\ t+r\theta\in U\}.
\]
Then $W$ is open, $g_0\in W$ (take $r=\gamma\beta$), and if $g_0+m\omega\in W$ with witness $r$, then $n=(m-\gamma)\beta+r$ is a positive integer with $\{n\theta\}\in U$ and $\lfloor\alpha n+\gamma\rfloor=m$. Since orbit closures of rotations of $\mathbb T^2$ are minimal, $\Phi_{\alpha,\gamma}(A)\supseteq R(g_0,W\cap Z)$, where $Z$ is the orbit closure of $g_0$.
\end{example}

\begin{rem}\label{density}
Many fibres $L_m=\{n:\Phi_{\alpha,\gamma}(n)=m\}$ may miss $A$; for instance when $\alpha>1$ the set of $m$ with $L_m=\varnothing$ already has density $1-1/\alpha$. This is no obstruction, because two sets of positive lower density may be disjoint (e.g.\ the even and the odd numbers). The elementary bound $\underline d(X\cap Y)\ge\underline d(X)+\underline d(Y)-1$ yields $X\cap Y\neq\varnothing$ only when $\underline d(X)+\underline d(Y)>1$, so a density count cannot show that a syndetic return set meets the set of empty fibres.
\end{rem}

\begin{rem}\label{gamma}
The hypothesis $\gamma\in(0,1)$ cannot simply be dropped. For $\alpha=1$, $\gamma=1$ we have $\Phi_{1,1}(A)=A+1$; the set $2\mathbb N$ is in $dc\mathcal{S}$ (rotation on $\mathbb Z/2\mathbb Z$), but $2\mathbb N+1$ is not, since every member of $dc\mathcal{S}$ is central, hence an IP set, and so contains $a+b$ for some $a,b$ in it, which is even if $a,b$ are odd.
\end{rem}

\section{The complete classification}\label{sec:classification}

In this section we determine exactly which $\Phi_{\alpha,\gamma}$, $\alpha>0$, $\gamma\in\mathbb R$, preserve $dc\mathcal S$, and we treat the dual family $dc\mathcal T$, the family $dc\mathcal{PS}$ and preimages. Throughout, $\|t\|$ denotes the distance from $t\in\mathbb R$ to the nearest integer, $\{t\}=t-\lfloor t\rfloor$, and for $E\subseteq\mathbb N$ we write $\Phi_{\alpha,\gamma}(E)$ for $\{\Phi_{\alpha,\gamma}(n):n\in E\}\cap\mathbb N$ and $\Phi_{\alpha,\gamma}^{-1}(E)=\{n\in\mathbb N:\Phi_{\alpha,\gamma}(n)\in E\}$.

By definition, $B$ is a set of pointwise recurrence if and only if $B$ meets every set $R(x,U)$ with $x\in U$ in a minimal system. Since $dc\mathcal S$ is upward closed, this gives
\begin{equation}\label{eq:duality}
B\in dc\mathcal T\iff B\cap D\neq\varnothing\ \text{for all }D\in dc\mathcal S\iff \mathbb N\setminus B\notin dc\mathcal S .
\end{equation}
Following \cite{GL25}, $E\in dc\mathcal{PS}$ means $E\supseteq D\cap B$ for some $D\in dc\mathcal S$ and $B\in dc\mathcal T$. Since $\mathbb N\in dc\mathcal T$, we have $dc\mathcal S\subseteq dc\mathcal{PS}$.

\begin{lemma}[Group extensions]\label{groupext}
Let $(X,T)$ be minimal, let $G$ be a compact metrizable abelian group and $g\in G$. Then every point of $X\times G$ has a minimal orbit closure under $T\times R_g$, where $R_g(h)=h+g$. Consequently, if $x\in U$ with $U\subseteq X$ open and $V\subseteq G$ is open with $h\in V$, then
\[
\{n\in R(x,U):\ h+ng\in V\}\in dc\mathcal S.
\]
\end{lemma}

\begin{proof}
Let $M\subseteq X\times G$ be a minimal set for $T\times R_g$ (Zorn's lemma). Its projection to $X$ is closed, nonempty, and $T$-invariant, hence equal to $X$. For $s\in G$, translation by $(0,s)$ is a homeomorphism commuting with $T\times R_g$, so $M+(0,s)$ is again minimal. Given $(x,h)$, pick $(x,h_0)\in M$; then $(x,h)\in M+(0,h-h_0)$, so the orbit closure of $(x,h)$ is this minimal set. The last assertion follows because $R\big((x,h),U\times V\big)$ is contained in the displayed set and $(x,h)\in U\times V$.
\end{proof}

Note that there is a covering map $\pi: \mathbb{R}^d \to \mathbb{T}^d$ given by $\pi(\eta_1,\dots,\eta_d)= (e^{2\pi i \eta_1},\dots,e^{2\pi i\eta_d})$. Therefore, we read the points of $\mathbb{T}^d$ as points from $\mathbb{R}^d.$

\begin{lemma}[Bohr recurrence]\label{bohr}
Let $E\in dc\mathcal{PS}$ (in particular, $E\in dc\mathcal S$), $\eta_1,\dots,\eta_d\in\mathbb R$ and $\varepsilon>0$. Then there is $m\in E$ with $\|m\eta_i\|<\varepsilon$ for all $i$.
\end{lemma}

\begin{proof}
Let $E\supseteq D\cap B$ with $D\supseteq R(x,U)$, $x\in U$, and $B\in dc\mathcal T$. By Lemma~\ref{groupext} with $G=\mathbb T^d$, $g=(\eta_1,\dots,\eta_d)$, $h=0$ and $V=\{t:\|t_i\|<\varepsilon\ \forall i\}$, the set $D'=\{n\in R(x,U):\|n\eta_i\|<\varepsilon\ \forall i\}$ is in $dc\mathcal S$. Note that $D'\subseteq R(x, U)\subseteq D.$ So by \eqref{eq:duality}, $B\cap D'\neq\varnothing$, and any $m$ in this intersection works.
\end{proof}

Thus a set that avoids a Bohr neighbourhood of $0$ is not in $dc\mathcal{PS}$. The next lemma shows that \emph{one-sided} Bohr sets are nevertheless in $dc\mathcal S$; this is what makes the case $\gamma=0$ subtle.

\begin{lemma}[One-sided Bohr sets]\label{onesided}
Let $\eta\in\mathbb R\setminus\mathbb Q$ and $0<\varepsilon<1$. Then
\[
\{m\in\mathbb N:\{m\eta\}\in(0,\varepsilon)\}\in dc\mathcal S\quad\text{and}\quad \{m\in\mathbb N:\{m\eta\}\in(1-\varepsilon,1)\}\in dc\mathcal S.
\]
\end{lemma}

\begin{proof}
 Consider the dynamical system $X$=$(\{0,1\}^{\mathbb Z}, \sigma)$, where $\sigma$ is the shift.  Define a point $y=(y_n)_{n \in \mathbb Z} \in X$ given by 
 \[
y_n=  \begin{cases} 1, &  \mbox{ if }\{n\eta\}\in[0,\varepsilon),\\ 0, & \mbox{ if } \{n\eta\}\in[\varepsilon, 1).
\end{cases}
 \]
 Choose a neighborhood $U=\{z=(z_n)_{n\in \mathbb Z} \in X: z_0=1\}$ of $y$. Then one checks that the return set $R(y, U)$ for the above dynamical system is given by
 \[
R(y,U)=\{m\in\mathbb N:\{m\eta\}\in[0,\varepsilon)\}=\{m\in\mathbb N:\{m\eta\}\in(0,\varepsilon)\}.
\]
The last equality holds because $m\eta\notin\mathbb Z$ for $m\ge1$. Hence the first set is  $dc\mathcal S$. Similarly, the second set is the first one for $-\eta$ in place of $\eta$.
\end{proof}


\begin{lemma}\label{dilation}
If $C\in dc\mathcal S$ and $q\in\mathbb N$, then $C/q:=\{t\in\mathbb N:qt\in C\}$ and $qC:=\{qt:t\in C\}$ are in $dc\mathcal S$.
\end{lemma}

\begin{proof}
See \cite[Lemma 3.4]{GL25}.
\end{proof}

\begin{lemma}\label{preimage}
Let $\alpha>0$, $\gamma\in(0,1)$, and let $J\subseteq(0,1)$ be an open interval containing $\gamma$. If $D\in dc\mathcal S$, then
\[
\{n\in\mathbb N:\ \Phi_{\alpha,\gamma}(n)\in D,\ \{\alpha n+\gamma\}\in J\}\in dc\mathcal S.
\]
In particular ($J=(0,1)$), $\Phi_{\alpha,\gamma}^{-1}(D)\in dc\mathcal S$.
\end{lemma}

\begin{proof}
Let $D\supseteq R(y,V)$ with $(Y,S)$ minimal and $y\in V$. By Lemma~\ref{linver} we may assume $S$ is a homeomorphism. Let $\psi$ be the suspension flow on $\widetilde{\Sigma Y}$, as in \S \ref{susflow}, and let $p=[y,\gamma]$. The set $O=\{[v,s]:v\in V,\ s\in J\}$ is open, by (F3) applied to the open set $V\times J\subseteq Y\times(0,1)$, and $p\in O$. For $n\in\mathbb N$,
\[
\psi_{\alpha n}(p)=\big[S^{\lfloor \alpha n+\gamma\rfloor}y,\ \{\alpha n+\gamma\}\big].
\]
So $\psi_{\alpha n}(p)\in O$ means $\{\alpha n+\gamma\}\in J$ and $S^{\Phi(n)}y\in V$, where $\Phi=\Phi_{\alpha,\gamma}$. 

\medskip

Let $F$ be the set of $n\ge1$ with $\Phi(n)=0$. Thus $F= [-\frac{\gamma}{\alpha}, \frac{1-\gamma}{\alpha})\cap \mathbb N,$ hence finite. For $n\in F$ we have $\psi_{\alpha n}(p)\ne p$, otherwise $\{\alpha n+\gamma\}=\gamma$, so $\alpha n\in\mathbb Z$ and $\Phi(n)=\alpha n\ge1$. Hence $O'=O\setminus\{\psi_{\alpha n}(p):n\in F\}$ is open and contains $p$. Let $Z$ be the orbit closure of $p$ under $\psi_\alpha$, which is minimal by Lemma~\ref{rettimebeta}. If $\psi_\alpha^n(p)\in O'$, then $\Phi(n)\ge1$ and $S^{\Phi(n)}y\in V$, so $\Phi(n)\in R(y,V)\subseteq D$ and $\{\alpha n+\gamma\}\in J$. Thus the displayed set contains $R_{\psi_\alpha}(p,O'\cap Z)$.
\end{proof}

\subsection{The classification}

\begin{theorem}\label{class}
Let $\alpha>0$, $\gamma\in\mathbb R$ and $\Phi=\Phi_{\alpha,\gamma}$. The following are equivalent.
\begin{enumerate}
\item[(i)] $\Phi(A)\in dc\mathcal S$ for every $A\in dc\mathcal S$.
\item[(ii)] $\Phi^{-1}(D)\in dc\mathcal S$ for every $D\in dc\mathcal S$.
\item[(iii)] $\Phi(B)\in dc\mathcal T$ for every $B\in dc\mathcal T$.
\item[(iv)] $\Phi(E)\in dc\mathcal{PS}$ for every $E\in dc\mathcal{PS}$.
\item[(v)] Either $0<\gamma<1$, or $\gamma=0$ and $\alpha\in\mathbb Q$.
\end{enumerate}
\end{theorem}

This answers both questions: $dc\mathcal S$, $dc\mathcal T$ and $dc\mathcal{PS}$, as well as $dc\mathcal S$ under preimages, are preserved for exactly the same parameters. In particular, $\Phi_{\alpha,\gamma}$ preserves these families for every $\gamma\in(0,1)$, and $\Phi_{\alpha,0}(n)=\lfloor\alpha n\rfloor$ preserves them if and only if $\alpha$ is rational.

\begin{proof}[Proof of (ii)$\Leftrightarrow$(iii)]
Assume (ii). If $B\in dc\mathcal T$ and $D\in dc\mathcal S$, then $B\cap\Phi^{-1}(D)\neq\varnothing$ by \eqref{eq:duality}, so $\Phi(B)\cap D\ne\varnothing$. Hence $\Phi(B)\in dc\mathcal T$. Conversely, if $D\in dc\mathcal S$ and $\Phi^{-1}(D)\notin dc\mathcal S$, then $B:=\mathbb N\setminus\Phi^{-1}(D)\in dc\mathcal T$ by \eqref{eq:duality}. But $\Phi(B)\cap D=\varnothing$, so $\Phi(B)\notin dc\mathcal T$.
\end{proof}

\begin{proof}[Proof of (v)$\Rightarrow$(i),(ii)]
If $0<\gamma<1$, (i) is Theorem~\ref{main} and (ii) is Lemma~\ref{preimage}. If $\gamma=0$ and $\alpha=p/q$, then $\Phi(qt)=pt$. Hence $\Phi(A)\supseteq p\,(A/q)$ and $\Phi^{-1}(D)\supseteq q\,(D/p)$, and both sets lie in $dc\mathcal S$ by Lemma~\ref{dilation}.
\end{proof}

For (iv) we use an abstract criterion.

\begin{lemma}\label{dcPScrit}
Suppose $\Phi$ satisfies (i), and there is $N_0\subseteq\mathbb N$ such that $\Phi|_{N_0}$ is injective, $D\cap N_0\in dc\mathcal S$ for every $D\in dc\mathcal S$, and $\Phi^{-1}(C)\cap N_0\in dc\mathcal S$ for every $C\in dc\mathcal S$. Then $\Phi$ satisfies (iv).
\end{lemma}

\begin{proof}
Let $E\supseteq D\cap B$ with $D\in dc\mathcal S$ and $B\in dc\mathcal T$, and put $D_0=D\cap N_0\in dc\mathcal S$. Set
\[
D'=\Phi(D_0)\in dc\mathcal S,\qquad B'=\mathbb N\setminus\Phi(D_0\setminus B).
\]
If $m\in D'\cap B'$, then $m=\Phi(n)$ with $n\in D_0$, and $n\notin D_0\setminus B$; so $n\in D_0\cap B$ and $m\in\Phi(E)$. Hence $\Phi(E)\supseteq D'\cap B'$. It remains to see that $B'\in dc\mathcal T$, i.e.\ by \eqref{eq:duality} that $\Phi(D_0\setminus B)\notin dc\mathcal S$. Suppose $\Phi(D_0\setminus B)\supseteq C\in dc\mathcal S$. If $n\in\Phi^{-1}(C)\cap N_0$, then $\Phi(n)=\Phi(n')$ for some $n'\in D_0\setminus B\subseteq N_0$, so $n=n'$ by injectivity. Thus $\mathbb N\setminus B\supseteq D_0\setminus B\supseteq \Phi^{-1}(C)\cap N_0\in dc\mathcal S$, contradicting $B\in dc\mathcal T$.
\end{proof}

\begin{proof}[Proof of (v)$\Rightarrow$(iv)]
Suppose $0<\gamma<1$. Fix $0<\rho<\min(\alpha/2,\gamma,1-\gamma)$, let $J=(\gamma-\rho,\gamma+\rho)$, and let $N_0=\{n:\{\alpha n+\gamma\}\in J\}$.
We first show that $\Phi$ is injective on $N_0$.  Assume that $\Phi(n)=\Phi(n')$ with $n,n'\in N_0$, then $|\alpha(n-n')|=|\{\alpha n+\gamma\}-\{\alpha n'+\gamma\}|<2\rho<\alpha$, so $n=n'$. Note that for any $D \in dc\mathcal S$ we have  $D\cap N_0\in dc\mathcal S$ by Lemma~\ref{groupext} with $G=\mathbb T$, $g=\alpha$, $h=\gamma$, $V=J$. On the other hand, for any $C \in dc\mathcal S,$  the set $\Phi^{-1}(C)\cap N_0\in dc\mathcal S$ by Lemma~\ref{preimage}. Hence by Lemma \ref{dcPScrit}, $\Phi(E)$ is $dc\mathcal{S}$ for every $E \in dc \mathcal{S}.$

\medskip
Next, if $\gamma=0$ and $\alpha=p/q$, consider  $N_0=q\mathbb N$.
Then  $\Phi(qt)=pt$ is injective map  on $N_0$. Note again that for every $D \in dc\mathcal{S},$ $D\cap q\mathbb N\in dc\mathcal S$ by Lemma~\ref{groupext} with $G=\mathbb Z/q\mathbb Z$, $g=1$, $h=0$, $V=\{0\}$. Also, for every $C \in dc\mathcal{S}$, we have  $\Phi^{-1}(C)\cap q\mathbb N\supseteq q(C/p)\in dc\mathcal S$ by Lemma~\ref{dilation}.

In this case also Lemma~\ref{dcPScrit} implies the result.
\end{proof}

\begin{proof}[Proof of $\neg$(v)$\Rightarrow\neg$(i), $\neg$(ii), $\neg$(iv)]
Since $dc\mathcal S\subseteq dc\mathcal{PS}$, it suffices to find $A\in dc\mathcal S$ with $\Phi(A)\notin dc\mathcal{PS}$, and $D\in dc\mathcal S$ with $\Phi^{-1}(D)\notin dc\mathcal S$. In each case we show that the relevant set avoids a Bohr neighbourhood of $0$ and apply Lemma~\ref{bohr}. Write $\gamma=k+\gamma'$ with $k=\lfloor\gamma\rfloor$ and $\gamma'\in[0,1)$, and put $\beta=1/\alpha$.

If (v) fails, then we have three cases, those are (a) $\gamma<0$ and $\alpha\in (0, \infty)$, (b) $\gamma\ge 1$ and $\alpha\in (0, \infty)$, and (c) $\gamma=0$ and $\alpha \notin \mathbb Q$. For the first two cases $k \neq 0$ and for the last case $k=0.$

Let us analyse case-by-case.

\smallskip
\emph{Case 1: $k\neq0$, and $\gamma'>0$ or $\alpha\in\mathbb Q$.} Let $\theta=\alpha/(2k)$. Choose $\delta>0$ with $\delta(1+\tfrac1{2|k|})<\tfrac14$, with $\delta<\min(\gamma',1-\gamma')$ if $\gamma'>0$, and with $\delta<1/q$ if $\alpha=p/q$. Let
\[
N_\delta=\{n\in\mathbb N:\|n\alpha\|<\delta,\ \|n\theta\|<\delta\}.
\]
Here $||.||$ is the distance to the nearest integer, not the absolute value $|.|.$ One may define this function as 
\[
||x||=\min_{z\in \mathbb Z}|x-z|= \min(\{x\}, 1-\{x\}).
\]
This is a natural metric on the circle.

For $n\in N_\delta$ write $\alpha n=N+e$ with $N\in\mathbb Z$ and $|e|= ||n\alpha||<\delta$. This is always possible as one may choose $N =\lfloor \alpha n +\frac{1}{2}\rfloor$ and $e= \alpha n -N.$

If $\gamma'>0$, then $e+\gamma' \in (\gamma'-\delta, \gamma'+\delta) \subseteq (0,1)$, since $\delta < \min(\gamma', 1-\gamma').$ Thus 
\[
\lfloor n\alpha+\gamma\rfloor= \lfloor N +k +e+\gamma'\rfloor = N +k +\lfloor e+\gamma'\rfloor= N+k.
\]

If $\alpha \in \mathbb Q.$ Then consider $\alpha = p/q.$ By division algorithm $np= qs+r$ with $s \in \mathbb  Z$ and $0\le r< q.$ Thus 
\[
||n \alpha||= \frac{\min(r, q-r)}{q}< \delta < \frac{1}{q}.
\]

Thus $r =0,$ hence $n\alpha=s\in \mathbb Z.$ Which implies $e =0,$ and $e+\gamma'=\gamma'$. This gives $\lfloor e +\gamma'\rfloor =0,$ so $\Phi(n)=N+k$. Using this we have
\[
\frac{\Phi(n)}{2k}=\theta n-\frac{e}{2k}+\frac12 .
\]

Since $N=\alpha n-e$ and $\alpha/(2k)=\theta$,
\[
\frac{\Phi(n)}{2k}=\frac{N}{2k}+\frac12=\theta n-\frac{e}{2k}+\frac12=j+\frac12+g,
\qquad g:=f-\frac{e}{2k},
\]

and $|g|\le|f|+|e|/(2|k|)<\delta\big(1+\tfrac1{2|k|}\big)<\tfrac14$. Hence
$\tfrac12+g\in(\tfrac14,\tfrac34)$ and
\[
\Big\|\frac{\Phi(n)}{2k}\Big\|=\Big\|\tfrac12+g\Big\|=\tfrac12-|g|>\tfrac14 .
\]

Take $A=N_\delta$, which is in $dc\mathcal S$ by Lemma~\ref{groupext} with $X$ a point and $G=\mathbb T^2$. Then $\Phi(A)\subseteq\{m:\|m/(2k)\|>1/4\}$, so $\Phi(A)\notin dc\mathcal{PS}$ by Lemma \ref{bohr}. Take $D=2|k|\mathbb N$, which is in $dc\mathcal S$. But $\Phi^{-1}(D)\cap N_\delta=\varnothing$, because if there is some $n \in \Phi^{-1}(D)\cap N_\delta$, then $||\frac{\Phi(n)}{2k}||> 1/4$, on the other hand $\Phi(n)= 2|k|m$ for some $m \in \mathbb N,$ which forces that $||\frac{\Phi(n)}{2k}||=0$ as $||m||=0.$ So $\Phi^{-1}(D)\notin dc\mathcal S$.

\smallskip
\emph{Case 2: $\gamma'=0$ and $\alpha\notin\mathbb Q$}, so $\gamma=k\in\mathbb Z$ and $\beta\notin\mathbb Q$. For $n\in\mathbb N$ we have $\alpha n\notin\mathbb Z$ and $\Phi(n)=\alpha n-\{\alpha n\}+k$, hence
\[
\Phi(n)\beta\equiv k\beta-\{\alpha n\}\beta\pmod 1.
\]
Let $a=\{k\beta\}$ and $b=\{(k-1)\beta\}$. Choose $c>0$ small and observe:
\begin{enumerate}[label=(\roman*)]
    \item if $\{\alpha n\}\in(0,c)$, then $\{\Phi(n)\beta\}\in(a-c\beta,a)$ $\pmod{1}$.
\item if $\{\alpha n\}\in(1-c,1)$, then $\{\Phi(n)\beta\}\in(b,b+c\beta)$.
\end{enumerate}
\emph{Subcase $k\neq1$.} Here $b\in(0,1)$. Let $A=\{n:\{n\alpha\}\in(1-c,1)\}$, which is in $dc\mathcal S$ by Lemma~\ref{onesided}. Then $\Phi(A)\subseteq\{m:\{m\beta\}\in(b,b+c\beta)\}$. Since $0<b<b+c\beta<1$ for small $c$, $\Phi(A)$ avoids a Bohr neighbourhood of $0$.

Let $D=\{m:\{m\beta\}\in(0,\varepsilon)\}$, which is in $dc\mathcal S$ by Lemma~\ref{onesided}. If $\|n\alpha\|<c$, then $\{\Phi(n)\beta\}$ lies in $(b,b+c\beta)$ or in $(a-c\beta,a)$ modulo $1$. For $c$ and then $\varepsilon$ small, neither interval meets $(0,\varepsilon)$: when $k=0$ we have $a=0$, and $(a-c\beta,a)$ is $(1-c\beta,1)$. Hence $\Phi^{-1}(D)\cap\{n:\|n\alpha\|<c\}=\varnothing$.

\emph{Subcase $k=1$.} Here $a=\{\beta\}\in(0,1)$ and $b=0$. Let $A=\{n:\{n\alpha\}\in(0,c)\}\in dc\mathcal S$. Then $\Phi(A)\subseteq\{m:\{m\beta\}\in(a-c\beta,a)\}$, which avoids a Bohr neighbourhood of $0$. Let $D=\{m:\{m\beta\}\in(1-\varepsilon,1)\}\in dc\mathcal S$ with $\varepsilon<1-a$. If $\|n\alpha\|<c$, then $\{\Phi(n)\beta\}\in(a-c\beta,a)\cup(0,c\beta)$, which is disjoint from $(1-\varepsilon,1)$ for small $c$. Hence $\Phi^{-1}(D)$ avoids $\{n:\|n\alpha\|<c\}$.

In every case Lemma~\ref{bohr} gives $\Phi(A)\notin dc\mathcal{PS}$ (so $\Phi(A)\notin dc\mathcal S$) and $\Phi^{-1}(D)\notin dc\mathcal S$. Together with (ii)$\Leftrightarrow$(iii), this completes the proof.
\end{proof}





\vspace{0.5cm}
\end{document}